\documentclass[11pt,a4paper]{article}
\usepackage[T1]{fontenc}
\usepackage[margin=25mm,top=23mm,bottom=23mm,headheight=15pt,headsep=7mm]{geometry}
\usepackage{amsmath,amsthm}
\usepackage{newtxtext,newtxmath}
\usepackage{microtype,booktabs,enumitem,graphicx}
\usepackage{tikz,float}
\usetikzlibrary{arrows.meta,calc}
\usepackage{fancyhdr,caption,needspace}
\usepackage[bookmarksnumbered,hypertexnames=false]{hyperref}
\definecolor{ink}{HTML}{17374C}
\definecolor{teal}{HTML}{006B65}
\hypersetup{colorlinks=true,linkcolor=ink,citecolor=teal,urlcolor=teal,
 pdftitle={Canonical Classes of Conformal Subgraphs of Matching Covered Graphs},
 pdfsubject={Short version - exact values for the canonical class problem - 2026-12-27},
 pdfauthor={Yaxian Zhang and Fuliang Lu}}
\setlist{topsep=4pt,itemsep=2pt,parsep=0pt,leftmargin=1.9em}
\newtheorem{theorem}{Theorem}[section]
\newtheorem{conjecture}[theorem]{Conjecture}
\newtheorem{lemma}[theorem]{Lemma}
\newtheorem{proposition}[theorem]{Proposition}
\newcommand{\PP}{\mathcal P}
\definecolor{rust}{HTML}{A43A24}
\definecolor{blue}{HTML}{1F5099}
\tikzset{rededge/.style={draw=rust,line width=1.4pt},
 blueedge/.style={draw=blue,line width=1.3pt,densely dashed},
 greenedge/.style={draw=teal,line width=1.6pt,dotted,line cap=round},
 pt/.style={circle,fill=ink,inner sep=1.65pt},
 hollow/.style={circle,draw=ink,fill=white,inner sep=2pt,line width=.9pt}}
\title{Canonical Classes of Conformal Subgraphs\\[4pt]
of Matching Covered Graphs}
\author{Yaxian Zhang\textsuperscript{1} and Fuliang Lu\textsuperscript{2,}\thanks{%
  Corresponding author.\newline
  E-mails:\ \href{mailto:yaxianzhang@sicnu.edu.cn}{yaxianzhang@sicnu.edu.cn} (Y.~Zhang),
  \href{mailto:flianglu@163.com}{flianglu@163.com} (F.~Lu).}}
\date{\textsuperscript{1}\,School of Mathematical Sciences, Sichuan Normal University,
  Chengdu, 610068, China\\[2pt]
  \textsuperscript{2}\,School of Mathematics and Statistics \& Fujian Key Laboratory of
  Granular Computing and Applications,\\
  Minnan Normal University, Zhangzhou, 363000, China}
\makeatletter
\renewcommand{\@maketitle}{%
  \begin{center}
  {\LARGE\bfseries \@title\par}
  \vspace{7pt}
  {\large \@author\par}
  \vspace{4pt}
  {\small \@date\par}
  \vspace{4pt}
  \end{center}}
\makeatother
\newcommand{\minihead}[1]{\par\smallskip\noindent\emph{#1.}\enspace}
\begin{document}
\maketitle
\setlength{\abovedisplayskip}{7pt plus 2pt minus 2pt}
\setlength{\belowdisplayskip}{7pt plus 2pt minus 2pt}
\begin{abstract}
\noindent In 1983, Lov\'asz conjectured that every matching covered graph with
at least $k$ canonical classes has a conformal matching covered subgraph
with at least $k$ classes and cyclomatic number bounded in terms of $k$.
We determine the least such bound. It is $2k-7$ for $k\ge8$, and its first seven values are
$0,0,4,4,5,5,8$. If the original graph has exactly $q\ge6$ classes,
the least bound for retaining all $q$ classes is $2q-7$.
\end{abstract}

\section{Introduction}

\noindent A connected graph with an edge is \emph{matching covered} if
every edge belongs to a perfect matching, a set of disjoint edges
covering all vertices. Let $G-U$ denote deletion of the vertices in $U$.
By Kotzig~\cite{Kotzig} and Lov\'asz~\cite{L72,L}, every matching covered
graph $G$ has a unique partition $\PP(G)$ of $V(G)$ such that for distinct $x,y$,
\begin{equation}\label{eq:partition}
 x,y\text{ are in different classes of }\PP(G)
 \quad\Longleftrightarrow\quad G-\{x,y\}\text{ has a perfect matching}.
\end{equation}
The parts are the \emph{canonical classes} of $G$. Let $q(G)=|\PP(G)|$.
For an extension to arbitrary graphs, see Kita~\cite{Kita}.

A subgraph $H$ of $G$ is \emph{conformal} (or \emph{nice}) if $G-V(H)$
has a perfect matching, possibly empty. Its \emph{cyclomatic number}
is $c(H)=|E(H)|-|V(H)|+\kappa(H)$, where $\kappa(H)$ counts all
components, including isolated vertices. Graphs are finite and loopless.
We allow parallel edges, two of which form a cycle of length two.
Let $K_n$ denote the complete graph on $n$ vertices.

\begin{conjecture}[Lov\'asz, 1983, {\cite{L}}]\label{conj:lovasz}
There is a function $f(k)$ such that every matching covered graph
$G$ with $q(G)\ge k$ has a conformal matching covered subgraph $H$
with $q(H)\ge k$ and $c(H)\le f(k)$.
\end{conjecture}

Adjacent vertices are in different classes by~\eqref{eq:partition}.
In a bipartite graph, deleting two vertices in the same part leaves
unequal parts, so the two parts are the classes. Hence $q(G)\ge3$ if
and only if $G$ is nonbipartite.

Let $f_*(k)$ be the least bound in Conjecture~\ref{conj:lovasz}, that
is, the supremum over such $G$ of the minimum $c(H)$ among eligible $H$.

\begin{theorem}\label{thm:classes}
For every positive integer $k$,
\[
 f_*(k)=
 \begin{cases}
 0,&k=1,2,\\
 4,&k=3,4,\\
 5,&k=5,6,\\
 8,&k=7,\\
 2k-7,&k\ge8.
 \end{cases}
\]
If $G$ is matching covered with exactly $q\ge6$ classes, it has a
conformal matching covered subgraph $H$ with $q(H)=q$ and
$c(H)\le2q-7$. This bound is sharp for every $q\ge6$.
\end{theorem}

\minihead{The first four values}
A single edge is conformal and has two classes and cyclomatic number zero.
If $q(G)\ge3$, choose an inclusion-minimal nonbipartite conformal matching
covered subgraph $H$. Conformality is transitive by combining the outside
matchings. Thus every proper conformal matching covered subgraph of $H$
is bipartite. Also $H$ has no parallel edges, since removing a duplicate
would preserve all required properties. Lov\'asz~\cite{L} proved that
such an $H$ is obtained from
$K_4$ or the triangular prism by replacing edges with internally disjoint
odd paths. We call such a replacement an \emph{odd subdivision}.
On a matching covered graph of order at least four, this preserves
matching coverage and $q$~\cite{L}, and it leaves $c$ unchanged by
direct counting. In the prism, deleting one vertex of each triangle
leaves two disjoint edges as a perfect matching. After two deletions
in one triangle, use the joining edge at its surviving vertex and the
opposite triangle edge. Thus the two graphs have $(q,c)=(4,3)$ and
$(6,4)$, respectively. It follows that $f_*(3)\le f_*(4)\le4$.

Any odd subdivision of $K_4$ on at most six vertices contains two
triangles sharing an edge. The prism has no such pair. By the same
theorem its only nonbipartite conformal matching covered subgraph
is the prism itself. Thus $f_*(3)=f_*(4)=4$.

\minihead{A sharp example for retaining all classes}
Start with a $K_4$ on $a,b,c,d$. For $m\ge2$ add $m$ disjoint
pairs of new vertices $u_i,v_i$, and for each $i$ add the four edges
\[
                 au_i,\quad u_iv_i,\quad v_ib,\quad v_ic .
\]
Let $G$ be the resulting graph. A perfect matching of the $K_4$
extends using all $u_iv_i$. To cover $au_i$ and $v_ib$ use these
two edges, $cd$, and the other $u_jv_j$. Interchanging $b,c$
proves that $G$ is matching covered.

The vertices $a,v_1,\ldots,v_m$ are in one class, since deleting
$a,v_i$ isolates $u_i$. All other classes are singletons. Indeed,
two vertices of the $K_4$ can be deleted together. After deleting
$u_i$ and a vertex of the $K_4$, match $v_i$ to a surviving vertex
of $\{b,c\}$ and use the edge between the other two surviving
vertices of the $K_4$. After deleting $u_i,u_j$ use $v_ib,v_jc,ad$.
In each case use the remaining intact pairs. Hence $q(G)=m+4$.

Suppose a conformal matching covered subgraph $H$ retains all
classes. Distinct classes in $H$ remain distinct in $G$, since a
matching after two deletions extends outside $H$. Thus $H$ meets
every class of $G$, so it contains $b,c,d$ and every $u_i$. As $H$ has minimum degree at least
two, both edges at each $u_i$ are present. Thus $H$ is spanning
and its partition is unchanged. If $v_ib$ is missing, deleting
$u_i,c$ isolates $v_i$, a contradiction. Similarly each $v_ic$
is present. Also $d$ has degree three in $H$, since otherwise
its two neighbours would be in the same class. Finally, in
$H-\{a,d\}$ every $u_iv_i$ is forced, so $bc$ is present. Thus
\[
                  c(H)\ge (4m+4)-(2m+4)+1=2q(G)-7.
\]
Taking $m=k-4$ gives $f_*(k)\ge 2k-7$ for every $k\ge6$.

\minihead{The lower bounds at five and seven}
For $k\in\{5,7\}$ we use two members of the extremal family of
Lov\'asz and Plummer~\cite{LP}, each with one more class than $k$.
Let $n=2\lceil k/2\rceil=2m+2$, so $m\ge2$. Form $G_m$ from $m$
disjoint edges $x_i y_i$ by joining two new nonadjacent vertices $a,b$
to all $2m$ ends. The graph is \emph{bicritical}, meaning that
deleting any two distinct vertices leaves a perfect matching.
If the deleted vertices form a pair $x_i y_i$, match $a,b$ to the ends
of another pair. Otherwise match the surviving vertices of $\{a,b\}$
to the vertices left alone on the edges $x_i y_i$.
Use all remaining intact pairs. Thus $G_m$ is matching covered and $q(G_m)=n$.

Any matching covered subgraph $H$ with $q(H)\ge k$ is spanning,
since its order is even and at least $n-1$. At most one pair can
lie in the same class, so by~\eqref{eq:partition} at most one pair
can fail to leave a perfect matching on deletion.

If $x_i y_i$ is missing, choose $j\ne i$. Deleting $a,x_j$ leaves
$x_i,y_i$ with only $b$ as a possible mate, and deleting $b,x_j$
gives the same obstruction. If $ax_i$ is missing, so is $by_i$, since $H$
is matching covered and every perfect matching through $by_i$ in
$G_m$ uses $ax_i$. Deleting $b,y_i$ now isolates $x_i$, and deleting $a,x_i$
isolates $y_i$. Each case gives two forbidden pairs. By symmetry
$H=G_m$, so
\[
             f_*(k)\ge c(G_m)=5m-n+1=3\lceil k/2\rceil-4 .
\]

Lov\'asz and Plummer~\cite{LP} proved that a bicritical graph of
order $n\ge6$ that loses bicriticality on deletion of any edge
has at most $5(n-2)/2$ edges (see also Norine and Thomas~\cite{NT}).
The graphs $G_m$ attain equality. The argument above shows that
all their edges are needed even if one pair may lie in the same class.

\minihead{How the upper bound is proved}
Starting with six classes, we can gain more classes at a cost of at most
two independent cycles per new class. The difficulty is that one step
may take us well past $k$. To see why, consider two ears that must be
added together. We need a perfect matching after deleting their four
ends. Sections~\ref{sec:gamma} and~\ref{sec:step} show that every extra
edge needed for this matching forces the two end classes to split
into more parts.

Section~\ref{sec:six} supplies the starting bound for six classes.
In Section~\ref{sec:final} we use the forced edges to find a second
subgraph, which bounds the cost of the last step. This gives
$2k-6$. For $k\ge8$ we save the final cycle by going back one
step and removing one of two odd paths.

\section{Ears and canonical classes}\label{sec:classes}

\noindent We will use the following description of a class.
A graph is \emph{factor-critical} if deleting any one vertex
leaves a perfect matching.

\begin{theorem}[Kotzig and Lov\'asz {\cite{L72,L}}]\label{thm:class-components}
Let $G$ be a matching covered graph. A nonempty set $S\subseteq V(G)$
is a canonical class if and only if $G-S$ has exactly $|S|$ components
and each of them is factor-critical.
\end{theorem}

Parallel copies do not affect components or the existence of
perfect matchings, even after vertex deletions. For a class $S$,
each perfect matching sends one edge from $S$ to each component,
since all $|S|$ components are odd. Also, a matching covered graph
has no cut vertex. After deleting a vertex exactly one component is
odd, by considering a perfect matching, and no edge to an even
component could be covered.

Let $B(G)$ be the set of vertices having neighbours in at least
two classes. A vertex of degree two is outside $B(G)$, since
deleting its two neighbours, if distinct, isolates it. On a path whose internal vertices avoid $B(G)$, vertices two
steps apart are in the same class. The path therefore alternates
between two classes.

An \emph{odd ear} of $H$ is an odd path with distinct ends in $H$,
all internal vertices outside $H$ and no edge in $H$. A single new
edge is allowed. Let $H+Q$ denote the union with an ear $Q$,
and $H+A$ the addition of an edge set $A$, keeping parallel copies.

\begin{theorem}[Ear decomposition]\label{thm:ears}
A matching covered graph $G$ can be built from any conformal matching
covered subgraph $H$ by adding at each step one odd ear or two
vertex-disjoint odd ears. Each stage is conformal in $G$ and matching
covered. In a two-ear step neither ear alone gives a matching covered graph.
\end{theorem}
\begin{proof}
We give the argument for a prescribed starting graph. By Lov\'asz
and Plummer~\cite{LP}, if the edges occurring in perfect matchings
form a connected spanning subgraph, and adding a set of nonedges
creates a new perfect matching, at most two of them suffice.

At the current stage $K\ne G$, superpose a perfect matching $M$
of $G-V(K)$ and a perfect matching $N$ of $G$ through an edge
leaving $K$, or a missing edge if $K$ is spanning. Count common
edges twice. The path components pair up $V(K)$ and begin and
end with $N$-edges. Discard paths that are edges of $K$.
At least one odd ear remains.

Replace the ears by edges on $V(K)$. If one joins different
classes, it works alone by~\eqref{eq:partition}. Otherwise they
are distinct nonedges and, together with the discarded edges,
give a new perfect matching. The quoted result gives two edges
that work together. Parallel copies of old edges are immaterial
here, since we may keep one of each. Restore the chosen ears.
Their odd-numbered edges occur in the new matching and their
even-numbered edges extend any perfect matching of $K$. The
unused vertices outside are paired by $M$. Repeat until we reach $G$.
\end{proof}

In a step from $H$ to $H^+$, let $J$ be $H$ with the new ears
replaced by edges. Taking odd-numbered edges on used ears and
even-numbered edges on unused ones gives a bijection of perfect
matchings of $J$ and $H^+$. This still holds after deleting two
old vertices, since deletion of an end forces the interior to match
internally. Thus $J$ is matching covered. In a double step every
perfect matching uses both new edges or neither, since using just
one would allow that ear alone.

The classes on old vertices are the same in $J$ and $H^+$.
Each ear alternates between its end classes. Thus $q(H^+)=q(J)$
and $B(H^+)=B(J)$. Each added ear increases $c$ by one.

\begin{lemma}\label{lem:equal}
Let $K$ be a conformal matching covered subgraph of a matching
covered graph $G$. Then $q(K)\le q(G)$. At equality $K$ meets
all classes, $\PP(K)$ is the restriction of $\PP(G)$ and
$B(K)=B(G)$.
\end{lemma}
\begin{proof}
A perfect matching after two deletions in $K$ extends outside
$K$. Distinct classes therefore stay distinct, giving the first
two assertions at equality. In an ear decomposition from $K$
to $G$ no class can then split. A double step would separate
the two ends of each ear, previously in the same class.

In a single step replace the ear by an edge. For each class
$S$ the number of components after deleting $S$ stays $|S|$.
Thus no old components merge. Any vertex outside $B$ was isolated
on deleting its neighbour class and remains so. Vertices in $B$
retain their distinct neighbour classes. Restoring the ear leaves
$B$ unchanged.
\end{proof}

\begin{theorem}[Little {\cite{Little,L}}]\label{thm:little}
Any two distinct edges of a matching covered graph lie on a common
conformal even cycle.
\end{theorem}

For parallel edges use their two-cycle. Otherwise keep one copy of
each edge, including the two prescribed edges, and apply Little's
theorem on at least four vertices. The common edges of the two
perfect matchings differing on the cycle cover its complement.

\begin{lemma}\label{lem:insert}
Under equality in Lemma~\ref{lem:equal}, each component $W$ of
$G-V(K)$ and its edges to $K$ use only two classes. Any $z\in V(W)$
can be included by adding one odd ear of $K$ with interior in $W$,
keeping the resulting graph conformal and matching covered.
\end{lemma}
\begin{proof}
All vertices of $W$ are outside $B(G)$, so its edges and those to
$K$ run between the same two classes $X,Y$. Fix a perfect matching
$M$ of $G$ respecting $K$ and its complement. Keep $W$ and its edges
to $K$, identifying the ends in $K$ by class to two vertices $x,y$.
Add $xy$. The resulting bipartite graph has the perfect matching
$M|_W\cup\{xy\}$.

Every other edge lies on an $M$-alternating cycle in $G$, by
comparison with a perfect matching through it. If the cycle stays in $W$, it remains alternating.
Otherwise the segment through the chosen edge between consecutive
visits to $K$ starts and ends off $M$, so it is odd. Its ends are in opposite classes, so it closes through $xy$.
This also shows that both classes are reached from $W$. Hence the
auxiliary graph is matching covered. Take a conformal cycle through
$xy$ and an edge at $z$ by Theorem~\ref{thm:little}. Removing
$xy$ and restoring the actual ends gives the ear. Its ends are
in distinct classes of $K$, and the unused vertices are matchable.
\end{proof}

\minihead{Splitting a vertex}
We record one way of expanding several vertices at once. In an
ambient graph replace a vertex by a tree in which every edge is
replaced by a positive even path. Assign the incident edges to the
original nodes of the tree. In particular we may split a vertex
along an even path, with contacts at even positions.

\begin{lemma}\label{lem:split}
Under these replacements a conformal matching covered subgraph $H$
lifts to one with the same $c$ and at least as many classes.
Each vertex of $H$ can be represented by any retained tree node.
The same conclusion holds for odd subdivision of edges when
$|V(H)|\ge4$.
\end{lemma}
\begin{proof}
At a vertex of $H$ keep the smallest subtree joining the nodes
used by its edges. Discarded branches have even paths that can
be matched away from the subtree. To expose any retained node,
root the subtree there and match each even path so that it covers
the child but not the parent. This lifts every perfect matching,
also after deleting two representatives. Each retained tree edge has a
contact on either side. Perfect matchings through the two
corresponding incident edges thus cover both alternating choices
on its path. Apply the same rooting rule outside $H$, exposing
the node used by the outside matching.

For odd subdivisions use the matching correspondence above.
Every edge of $H$ can be used and avoided, as no edge is forced
in a matching covered graph on at least four vertices. Outside
$H$ use odd positions on paths of the outside matching and pair
all other unused interiors. Neither operation changes $c$, since
each path or tree adds equally many edges and vertices. A missing
edge stays missing, or its replacement path is omitted.
\end{proof}

\section{Deleting two vertices in each of two classes}\label{sec:gamma}

\noindent Fix two classes $X,Y$ of a matching covered graph $G$.
We will replace them by the two parts of a bipartite graph.
The vertices on each side record which deletions can be made
independently.

For each component $R$ of $G-Y$ meeting $X$ let $X_R=X\cap V(R)$.
Call these sets the \emph{groups} in $X$, and define the groups
$Y_C$ using the components $C$ of $G-X$. A component of
$G-(X\cup Y)$ is \emph{one-sided} if it has neighbours in just one
of $X,Y$, and \emph{two-sided} otherwise. One-sided components
with neighbours in $X$ are factor-critical components of $G-X$,
each adjacent to only one group. The same holds on the other side.

Each two-sided component $W$ has a perfect matching. Indeed, choose
neighbours $x\in X,y\in Y$ of $W$ and match $G-\{x,y\}$.
The $|X|-1$ components of $G-X$ other than the one containing $y$
need all remaining vertices of $X$. Thus $W$, in the component
containing $y$, sends no matching edge to $X$, and similarly none
to $Y$.

Form a bipartite graph $P$ on the groups. Keep each edge between
$X$ and $Y$ as a \emph{direct edge}, moving its ends to their
groups. Add one \emph{virtual edge} between $X_R$ and $Y_C$ if
$R,C$ intersect. This is equivalent to the presence of a two-sided
component $W$ joining the groups. Indeed, paths in $R$ to $X$ and
in $C$ to $Y$ from an intersection vertex give both contacts with
its component, and the converse is immediate.

\begin{lemma}\label{lem:four}
The graph $P$ is matching covered. Let $D$ consist of two vertices
of $X$ and two of $Y$. Then $G-D$ has a perfect matching if and
only if the four groups are distinct and deleting them from $P$
leaves a perfect matching. Direct matching edges are preserved
in both directions.
\end{lemma}
\begin{proof}
In any perfect matching of $G$, a two-sided component sends at
most one edge to each side by Theorem~\ref{thm:class-components}.
By parity it sends one to each or none. In the former case use
the virtual edge. For each virtual edge fix one such choice
$xa,by$ through some $W$, with $W-\{a,b\}$ matchable. This is
possible by taking a perfect matching through a contact edge.

The unique matching edge from $R$ to $Y$ gives one direct or
virtual edge at $X_R$. Hence all remaining vertices of $X_R$
go to one-sided components, one to each. There are therefore
$|X_R|-1$ of these. They can be assigned to $X_R\setminus\{x\}$
for \emph{any} $x\in X_R$ by a perfect matching of $R-x$, since
each needs a distinct neighbour. This holds symmetrically for
$Y_C$. The projected perfect matchings cover every edge of $P$,
and $P$ is connected since $G$ is connected and only direct
edges and two-sided components can link different groups.

If both deleted vertices of $X$ lie in one group, $|Y|-1$ odd
components of $G-Y$ need mates among just $|Y|-2$ vertices.
Thus any matching of $G-D$ covering all vertices requires distinct
groups on both sides. The unaffected components of $G-Y$ now
use all remaining vertices of $Y$, one each, and similarly for
$X$. The same projection works, with no direct or virtual edge
at a deleted group.

Conversely, in each group leave out the vertex deleted or used
by the indicated direct or virtual edge. Assign the other vertices
to the one-sided components as above and use factor-criticality.
Realize each virtual edge by its fixed choice and match unused
two-sided components internally. No component is required twice.
\end{proof}

\minihead{Which edges need to be kept}
If a spanning matching covered subgraph $G_0$ has the same partition
as $G$, the components after deleting any class $S$ are unchanged.
There are $|S|$ of them in both graphs. Thus the groups and the
pairs joined by virtual edges are unchanged. Given a perfect matching
of $G-D$, it suffices to add to $G_0$ only its missing direct edges.
Indeed they join different classes, so the resulting graph is matching
covered and has the same partition by containment. The projected
matching now lifts by Lemma~\ref{lem:four}.

\section{Increasing the number of classes}\label{sec:step}

\noindent Let $K$ be a conformal matching covered subgraph of $G$
with $3\le q=q(K)<q(G)$. We construct a conformal matching covered
subgraph $H$ of $G$ containing $K$ conformally with
\begin{equation}\label{eq:step}
             q(H)>q,\qquad c(H)-c(K)\le2(q(H)-q).
\end{equation}
In an ear decomposition from $K$, let $L\subset L^+$ be the first
step increasing the class count. Thus $q(L)=q$. We identify the
classes of $K$ with their extensions in $L$. Adding an ear by
Lemma~\ref{lem:insert} to include an outside vertex of $L$ will be
called an \emph{insertion}. It leaves the class count unchanged.

\subsection{One ear}

\noindent Let the ear have ends $x,y$ and let $S$ be a class that
splits. Its ends are in distinct classes and in different components
of $L-S$. Indeed, replace the ear by an edge. If an end is in $S$
or both are in one component, the same $|S|$ factor-critical
components remain, so $S$ cannot split. Conversely an edge joining
different components forces a split by Theorem~\ref{thm:class-components}.

If an end is isolated in $L-S$ and no such end belongs to $K$,
include one by an insertion. Let $K_0$ be the resulting graph, or $K$ if there
is no insertion. Fix a perfect matching $M$ of $L-V(K_0)$.
For each end $z$ still outside, choose $w$ in $K_0$ in a different
class from $z$. Superpose $M$ with a perfect matching of
$L-\{z,w\}$. The path from $z$ starts in $M$ and ends in $K_0$.
It is even, and its last vertex is in the class of $z$ by
Lemma~\ref{lem:insert}. Use a trivial path for an end in $K_0$.

Two nontrivial paths lie in different outside components. A common
component would use only the classes of $x,y$, connecting them
outside $S$. The new ends remain in different components after
deleting $S$. If an end in $K_0$ is isolated in $L-S$, the other end reaches
a distinct vertex outside $S$. Otherwise both paths avoid $S$,
since a path meeting $S$ would start at an outside vertex with
all neighbours in $S$.

The extended ear thus joins distinct classes of $K_0$ and splits
the class corresponding to $S$. The resulting graph $H$ is matching covered and conformal in
$L^+$ since the paths use whole pairs of $M$ outside $K_0$.
The cost is at most two cycles.

\subsection{Two ears}

\noindent Replace the ears by $x_1x_2,y_1y_2$. Each pair is in one
old class since neither ear works alone. The two classes $X,Y$
are distinct. Otherwise deleting the common class would leave
its components unchanged, yet its ends must separate. A perfect
matching using both edges gives a perfect matching $N$ of $L-D$,
where $D=\{x_1,x_2,y_1,y_2\}$.

Insert each $x_i$ still outside whose outside component uses $X,Y$.
Let $K_0$ be the result and $r\le2$ the number of insertions.
Their vertices all lie in $X\cup Y$. No remaining outside component
contains both an $x_i$ and a $y_j$.

\begin{figure}[ht]
\centering
\begin{tikzpicture}[x=1cm,y=1cm,font=\small]
\draw[ink!32,fill=teal!4,rounded corners=6pt] (-.72,-.20) rectangle (9.7,.60);
\node[ink] at (4.5,.16) {$K_0$};
\foreach \x/\letter/\i/\u in {0/a/1/x,2.6/a/2/x,6.4/b/1/y,9/b/2/y}{
  \draw[blueedge] (\x,.6)--(\x,1.92);
  \node[pt,label=below:$\letter_{\i}$] at (\x,.60){};
  \node[pt,label=above:$\u_{\i}$] at (\x,1.92){};
}
\draw[rededge] (0,1.92)--(2.6,1.92) (6.4,1.92)--(9,1.92);
\node[above,rust] at (1.3,1.92) {odd};
\node[above,rust] at (7.7,1.92) {odd};
\draw[greenedge] (3.6,.6) .. controls (3.6,1.96) and (5.4,1.96) .. (5.4,.6);
\node[pt,label=below:$u$] at (3.6,.60){};
\node[pt,label=below:$v$] at (5.4,.60){};
\node[above,teal] at (4.5,1.63) {odd};
\node[blue] at (1.3,1.19) {even paths};
\node[blue] at (7.7,1.19) {even paths};
\end{tikzpicture}
\caption{Extending the two ears to $K_0$. Each dashed path has even
length, possibly zero. The dotted path represents a possible edge
$uv$ of $E$. All the interiors are disjoint.}\label{fig:double}
\end{figure}
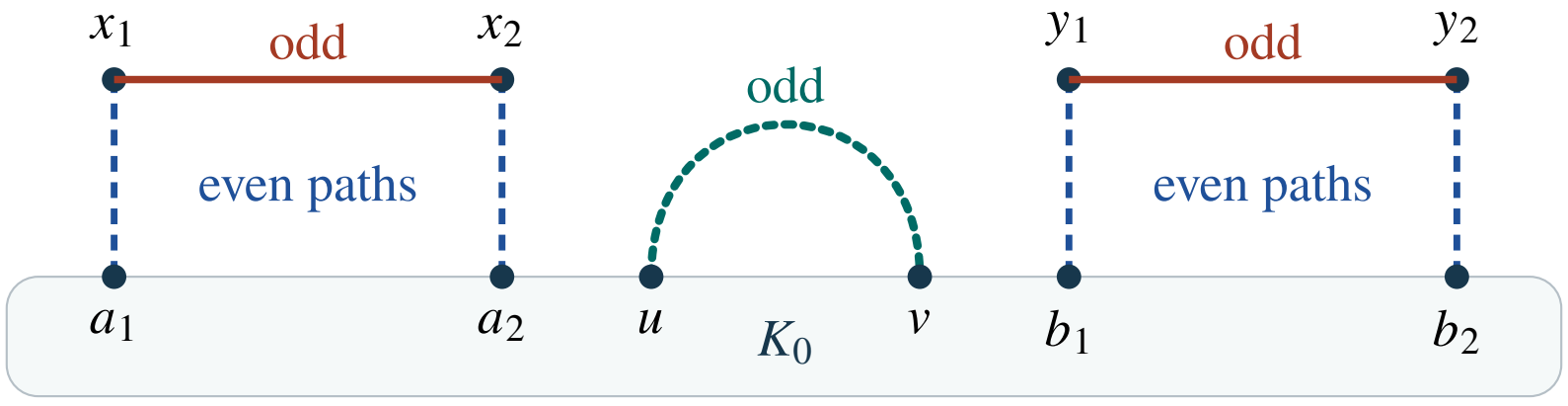

Superpose $N$ and a perfect matching $M$ of $L-V(K_0)$.
A path from an outside member of $D$ cannot end at another one.
Such a path would be odd, with ends in opposite classes of one
outside component. We thus have four disjoint even paths, possibly
trivial, to distinct vertices $D_0=\{a_1,a_2,b_1,b_2\}$ of $K_0$,
with $a_i\in X,b_i\in Y$. They extend the two ears as in
Figure~\ref{fig:double}.

The other path components pair the remaining vertices of $K_0$
by odd paths. Shorten them to edges, keeping edges of $K_0$ as
they are. All join distinct classes by Lemma~\ref{lem:insert}.
Together with $K_0$ they give a matching covered graph with the
same partition, since their expansion is conformal in $L$ and
contains $K_0$ conformally. Its deletion of $D_0$ leaves a perfect
matching. By Section~\ref{sec:gamma} we need add only edges between
$X$ and $Y$. Take a minimal set $E$ of these extra edges for which
$(K_0+E)-D_0$ has a perfect matching. Let
\[
       t=|E|,\qquad A=\{a_1a_2,b_1b_2\},\qquad J=K_0+E+A.
\]
Then $J$ is matching covered. Restore the paths for $E$ and the
extended ears to get $H$. All unused vertices of $L$ outside
$K_0$ are paired by $M$. Conversely the interiors of the added
ears and paths can all be paired internally. Thus $K$ is
conformal in $H$, $H$ is conformal in $L^+$ and
\begin{equation}\label{eq:twoears}
       c(H)=c(K)+r+t+2,\qquad q(H)=q(J).
\end{equation}

\subsection{What the extra edges force}

\noindent Let $P$ be the graph on groups of $K_0$ for $X,Y$, keeping
one labelled edge per adjacent pair. Let $Q=P+E$, with the ends
of $E$ moved to their groups. Adding these direct edges to $K_0$
does not change its partition or groups. Denote the groups of
$a_i,b_i$ by $A_i,B_i$, and let $D'=\{A_1,A_2,B_1,B_2\}$.
By Lemma~\ref{lem:four}, these groups are distinct and $Q-D'$
has a perfect matching $N'$. Every such matching uses all of $E$ by minimality and the
same lemma. In particular $Q$ is simple, since a parallel copy
would let us avoid an edge of $E$.

\begin{lemma}\label{lem:forced}
We have $q(J)\ge q+2+2t$.
\end{lemma}
\begin{proof}
We order the edges of $N'$ so that each forced edge separates
two parts of the list. On $N'$ draw an arc from $uv$ to $u'v'$
if $uv'$ is an edge of $Q-D'$ and the pairs differ, with left
ends named first. List the strongly connected components in an
order in which all arcs between components point forward. Such
an order exists by repeatedly removing a component with no incoming
arc. Order the pairs within each component arbitrarily.
Each $e\in E$ forms a component by itself, since a directed
cycle through it gives an alternating cycle on which we can switch
to avoid $e$.

Fix $e=U_eV_e\in E$. Let $S$ be the right ends of the pairs
preceding $e$, together with $V_e$, and $T$ the left ends of
the preceding pairs together with $A_1,A_2$ (Figure~\ref{fig:order}).
For the neighbourhood
of $S$ in $Q-e$ we have
\begin{equation}\label{eq:cut}
       N_{Q-e}(S)\subseteq T,\qquad |T|=|S|+1 .
\end{equation}
Indeed an edge from a later pair into $S$, or from $U_e$ to an
earlier right end, would give a backward arc between components.

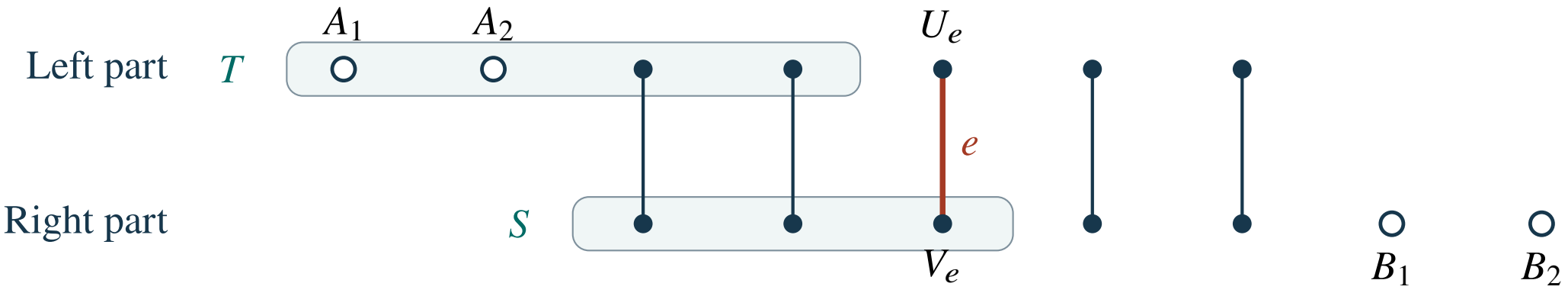
\begin{figure}[ht]
\centering
\begin{tikzpicture}[font=\small,x=1.30cm,y=1cm]
\draw[rounded corners=4pt,ink!55,fill=teal!6] (-.38,1.108) rectangle (3.45,1.572);
\draw[rounded corners=4pt,ink!55,fill=teal!6] (1.53,-.232) rectangle (4.47,.232);
\node[teal] at (-.74,1.34) {$T$};
\node[teal] at (1.17,0) {$S$};
\foreach \x in {2,3,5,6}{\draw[ink,thick] (\x,1.34)--(\x,0);
  \node[pt] at (\x,1.34){}; \node[pt] at (\x,0){};}
\draw[rededge] (4,1.34)--node[right,rust] {$e$} (4,0);
\node[pt,label distance=3pt,label=above:$U_e$] at (4,1.34){};
\node[pt,label distance=3pt,label=below:$V_e$] at (4,0){};
\foreach \x/\j in {0/1,1/2}{
  \node[hollow,label distance=3pt,label=above:$A_{\j}$] at (\x,1.34){};
  \node[hollow,label distance=3pt,label=below:$B_{\j}$] at ({7+\x},0){};
}
\node[anchor=east,ink] at (-1.07,1.34) {Left part};
\node[anchor=east,ink] at (-1.07,0) {Right part};
\end{tikzpicture}
\caption{The edges of $N'$ in order, with two pairs before $e$.
The shaded sets have sizes four and three. In $Q-e$ every neighbour
of $S$ lies in $T$. Edges outside $N'$ are omitted.}\label{fig:order}
\end{figure}

By Hall's theorem~\cite{Hall}, a set on one side of a bipartite
graph can be matched if each subset has at least as many neighbours
as vertices. In the matching covered graph $P$ every nonempty
proper subset on one side has at least one \emph{more} neighbour.
Equality would prevent every edge from outside the set into its
neighbourhood from being covered, contrary to connectivity.
Thus for any $Z\in T$, we can match $S$ onto $T-\{Z\}$ in $P$,
as $S$ misses $B_1,B_2$. Keeping the edges of $N'$ following $e$ gives a perfect
matching of $Q-\{U_e,Z,B_1,B_2\}$.

By Lemma~\ref{lem:four} we can now delete the actual left end of
$e$ and any vertex of $Z$ in $J$, using $b_1b_2$ to complete the
matching. Thus that end is separated from $a_1,a_2$ and all earlier
left ends of $E$. Also $a_1,a_2$ are adjacent. This gives $t+2$
classes within $X$, and symmetrically $t+2$ within $Y$. No old
classes merge.
\end{proof}

By~\eqref{eq:twoears}, $r+t+2\le 2(2+2t)$, proving~\eqref{eq:step}.
The lemma also applies when the base $K_0$ is bipartite.
Its classes are then its parts, and every group is a singleton.

\section{The starting bound at six classes}\label{sec:six}

\noindent We first describe what happens before the number of classes
reaches six. Call the vertices of $B(G)$ \emph{terminals} in this
section. For classes $U,V$ let $F_{UV}$ consist of the edges between
them and their ends. A nonterminal belongs to just one such graph.
We call it an internal vertex of that graph.

\begin{lemma}\label{lem:four-five}
Let $G$ be matching covered with $q(G)\in\{4,5\}$. Each edge of
$G$ belongs to a conformal odd subdivision of $K_4$. For each
vertex $z$ there is a conformal matching covered subgraph $K$
containing $z$ with $q(K)=q(G)$ and $c(K)=q(G)-1$.
\end{lemma}
\begin{proof}
\minihead{How to select a path}
Each component of $F_{UV}$ has at least two terminals, since $G$
has no cut vertex and has other classes. Suppose there are at most
three terminals in $F_{UV}$, with at least one on each side, and
the internal vertices are equally numerous on the two sides.
Then $F_{UV}$ is connected. Identify the terminals on the same
side and add a temporary edge between the two resulting vertices.
This bipartite graph is matching covered. Indeed, by balance a perfect
matching of $G$ uses equally many terminals on either side in
$F_{UV}$, hence either one on each side or none. Both alternatives
occur, since a sole terminal on one side has an edge to another class.

By Theorem~\ref{thm:little} a conformal cycle contains the temporary
edge and any prescribed original edge. Removing the temporary edge
and restoring the ends gives an odd path through the prescribed
edge, with a perfect matching of the unused internal vertices.
In particular we can prescribe an available end.

\minihead{Four classes}
A minimal nonbipartite conformal matching covered subgraph is an
odd subdivision of $K_4$, as the prism has six classes. If $q(G)=4$,
the branch vertices are exactly the terminals by
Lemma~\ref{lem:equal}, one per class. In each of the six pairs
the internal vertices balance. This holds on the subdivision and
persists under each subsequent ear, which alternates between the
two classes of its ends. Selecting one path per pair gives a
conformal odd subdivision of $K_4$ through any prescribed edge.

\minihead{How a fifth class appears}
For $q(G)=5$ take the step from four to five in an ear decomposition
from the subdivision. It adds one ear, since a double step splits
two classes. Let $S$ split. Before this step, deleting $S$ leaves
one component containing the other three terminals, linked by
their pair graphs. All remaining vertices are isolated, being
internal in pairs involving $S$. Thus one end of the ear is
internal in $F_{AS}$ for some $A$. Call it $a'$, let $a$ be the
terminal in $A$, and let the other end $y$ belong to a third class $C$. Let $s,c$ be the terminals in
$S,C$, respectively.

If $y$ is internal in $F_{CT}$ with $T\ne A,S$, then $T$ splits
as well, since $y$ is isolated off $T$ and $a'$ survives.
If $y$ is internal in $F_{CS}$, choose a subdivision through
both ends by the four-class construction and add the ear. Shorten
odd segments, so that the two paths from the terminal $s$ of $S$
are $sa'pa$ and $syrc$. Here $p,r$
are the next vertices after $a',y$ on the original paths. All
other paths and the ear can be shortened to edges. Now any two
of $s,p,r$ can be deleted together. Use $a'y$, match the survivor
to a neighbour in the triangle of the other terminals and match
the two remaining triangle vertices. All three belonged to $S$
before adding the ear. Separating them would give at least six
classes. Hence $y$ is the terminal of $C$ or is internal
in $F_{AC}$.

Choose a subdivision through $a',y$ as above and add the ear.
This conformal graph has five classes since $a'$ was isolated
off $S$ and the ear joins it to another component there. Call
the class containing $s$ now $B$, rename $s$ as $b$, and let
the fourth old terminal be $d\in D$. Only the odd positions on
the even path from $a$ to $a'$ can form the fifth class $P$
(Figure~\ref{fig:fifth}).
Indeed, all other old vertices of $S$ stay with $b$ by alternation
along the paths from $b$ to $a',c,d$. The odd positions in question
are equivalent by the degree-two rule, so they form $P$.

The terminals are $a,a',b,c,d$. If $y$ is internal, all its
neighbours are in $A$. The pairs present are
\[
               BC,BD,CD,\quad AB,AC,AD,\quad AP .
\]
In the first six the internal vertices balance, as seen on the
paths and the added ear. In $F_{AP}$ there is one more internal
vertex in $P$ than in $A$. These facts persist to $G$.
Indeed Lemma~\ref{lem:equal} fixes the terminals, so a first ear
from $P$ to a class other than $A$ is impossible, and each ear
adds equal numbers to its two classes.

\begin{figure}[ht]
\centering
\begin{tikzpicture}[font=\small,x=1cm,y=1cm,line width=.8pt,draw=ink]
\foreach \i/\shift in {1/0,2/7.65}{
 \begin{scope}[xshift=\shift cm]
 \coordinate (a) at (0,0);
 \coordinate (p) at (1.48,0);
 \coordinate (z) at (3.10,0);
 \coordinate (b) at (5.74,0);
 \coordinate (d) at (2.87,2.55);
 \coordinate (c) at (2.87,1.08);
 \draw (a)--(c)--(b)--(d)--(a) (c)--(d) (z)--(b);
 \draw[blueedge] (a)--(p)--(z);
 \ifnum\i=1
    \draw[rededge] (z)--(c);
    \node[above right=2pt] at (c) {$c=y$};
 \else
    \coordinate (y) at ($(a)!.36!(c)$);
    \coordinate (x) at ($(a)!.69!(c)$);
    \draw[rededge] (z)--(y);
    \node[hollow] at (y){};
    \node at (1.32,.835) {$y$};
    \node[hollow] at (x){};
    \node[above right=2pt] at (c) {$c$};
 \fi
 \node[pt,label=below:$a$] at (a){};
 \node[hollow,label=below:{\color{blue}$p$}] at (p){};
 \node[pt,label=below:$a'$] at (z){};
 \node[pt,label=below:$b$] at (b){};
 \node[pt,label=above:$d$] at (d){};
 \node[pt] at (c){};
 \end{scope}
}
\end{tikzpicture}
\caption{The fifth class. Each segment between consecutive dots is
odd. The new ear $a'y$ ends at $c$ or inside the $a,c$-path.
The odd positions on the dashed path from $a$ to $a'$, including
$p$, form $P$. Solid dots are terminals.}\label{fig:fifth}
\end{figure}
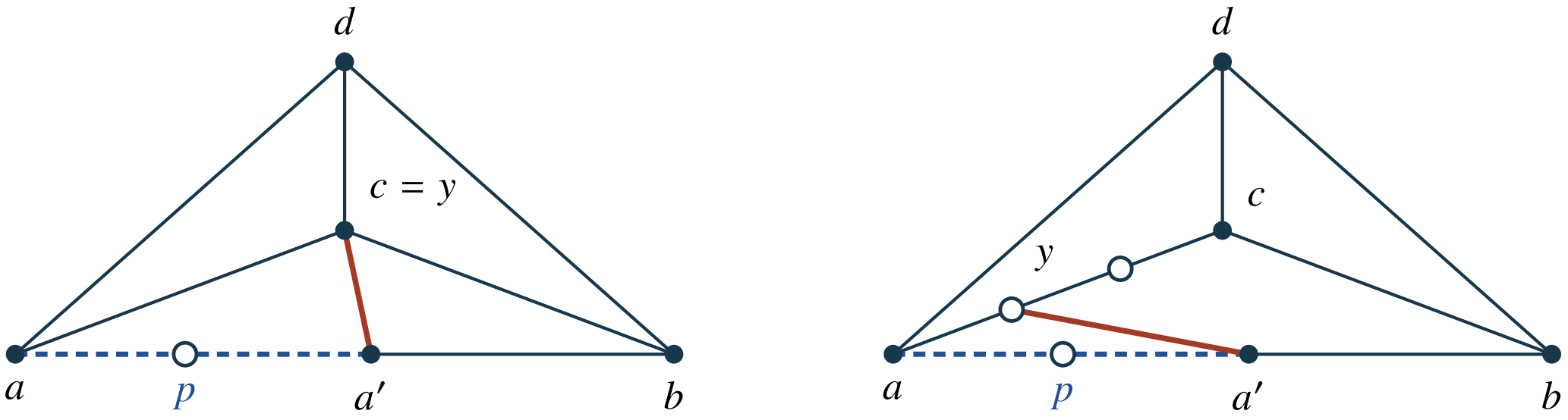

\minihead{Selecting the seven paths}
For the first six pairs use the odd paths described above.
In $F_{AP}$ add a vertex adjacent to $a,a'$. The imbalance
forces every perfect matching of $G$ to use just one of $a,a'$
there. Either can be left out since each has a neighbour outside
this pair. Thus the enlarged graph is matching covered, and
Little's theorem gives an even $a,a'$-path through any prescribed
edge with the unused internal vertices matchable.

The terminal $a$ has neighbours in $C,D$ and $a'$ in $B,C$.
We may use both $a,a'$ on the three paths to $b,c,d$. Even if
one path is fixed, its unused terminal in $A$ can be chosen on
one of the other two. One terminal in $A$ is used just once.
Combining its odd path with the even path gives a conformal odd
subdivision of $K_4$ containing all five terminals and the prescribed
edge.

Choose that edge incident with $z$. Start an ear decomposition
anew from this subdivision. At the first increase the isolated
end described above becomes a terminal, since it gains a neighbour
in a third class. It stays a terminal in $G$ and so is already
on the subdivision. The one-ear construction of
Section~\ref{sec:step} therefore needs no insertion. It gives
five classes and $c=4$, still containing $z$.
\end{proof}

\begin{proposition}\label{prop:six}
We have $f_*(5)=f_*(6)=5$.
\end{proposition}
\begin{proof}
The lower bounds and the case $q(G)=5$ are settled. For $q(G)\ge6$
we prove the upper bound by induction on $|V(G)|$. A conformal
odd subdivision of the prism suffices. Otherwise start from one
of $K_4$ and take the first step $L\subset L^+$ reaching at least
six classes.

For a single ear, choose in $L$ the subgraph of
Lemma~\ref{lem:four-five}, including one end isolated off the
splitting class if there is one. The one-ear construction costs
just one cycle. This gives at least six classes with $c\le5$,
unless we went from four to five. In that event restart the
decomposition of $G$ at the five-class subgraph. The predecessor
of the next increase has five classes. If this increase uses one
ear, the same argument now suffices. Otherwise proceed as follows.

\minihead{Reducing a double step}
Let the four ends be two each in $U,V$ of $L$. We will replace
part of $L$ by a temporary edge $e=uv$ of a smaller bipartite
matching covered graph $R$. The four ends will have distinct
representatives in $R$, two on either side, whose deletion leaves
a perfect matching. In both constructions below, the part represented
by $e$ consists of five paths giving $K_4-uv$, with other vertices
$r,s$. We use the notation and the paths of
Lemma~\ref{lem:four-five}. For four classes let $a,b,c,d$ be their
terminals and $A,B,C,D$ their classes.

\minihead{Two classes among $A,B,C,D$}
Take $F_{UV}$, identifying $a,a'$ if both occur and using the
single available one if only one occurs. Add the temporary edge
between the resulting terminals $u,v$. This is the graph $R$
used to select an odd path. It is also the graph on groups, up to
parallel copies. Indeed, on the $U$ side the terminals of $U$
and every vertex of $U$ outside $F_{UV}$ are in one group.
The other pair graphs are connected, and the two terminals of
$A$, when present on this side, are joined by the even path in
$F_{AP}$. All internal vertices of $U$ in $F_{UV}$ are isolated
off $V$. The same holds on the other side. Only the two terminal
groups admit a virtual edge, and a path through another terminal
class supplies one.

Represent each end by its group. Lemma~\ref{lem:four} gives the
required matching after deletion. Select one path in each other
pair, including any end internal there. This is possible since
at most one end on either side is in a terminal group, and the
two sides prescribe different paths. Contract the even path if
present and shorten the five other selected paths to edges.
They give the promised $K_4-uv$.

\minihead{One class is $P$}
The other must be $A$, as all of $P$ stays connected through
$F_{AP}$ on deleting $B,C$ or $D$. In $A$ the only nonsingleton
group consists of $a,a'$ and the vertices of $A$ outside $F_{AP}$, linked
through the triangle on $b,c,d$. Every group in $P$ is a singleton.
Select paths to that triangle using both $a,a'$ and including
any end internal to one of those paths. There is at most one
such end. Relabel so that $a'$ is used just for $b$. Select the triangle
paths as well.

Here $R$ is $F_{AP}$ with $b$ joined to $a,a'$. Let $e=ab$ be
temporary and let $a'b$ stand for the selected path. The other
five paths give $K_4-ab$. Represent an end outside $F_{AP}$ by
the terminal in $A$ of its path and leave the other ends in place.
The graph on groups identifies $a,a'$ in $F_{AP}$ and has no
virtual edge, since $P$ has neighbours only in $A$. Lift its
matching after deletion by matching $b$ to whichever of $a,a'$ is
neither used nor deleted. This verifies the required properties
of $R$ in the second case.

\minihead{Expanding the temporary edge}
Let $J$ be $R$ with an edge joining the representatives on each
side. It is matching covered by the four-deletion matching and
is nonbipartite. It omits $r,s$, so it has fewer vertices than $G$.
If $q(J)\ge6$, induction gives a conformal matching covered subgraph
with at least six classes and $c\le5$. In the ambient graph replace
$e$ by the path $ursv$ and apply Lemma~\ref{lem:split}. This suffices
since $ursv$ is a spanning path of $K_4-uv$.

Otherwise $q(J)$ is four or five. Take a conformal odd subdivision
of $K_4$ through $e$ by Lemma~\ref{lem:four-five}. Replace $e$ in
it by all of $K_4-uv$. This raises $c$ from three to five. Matchings
avoiding $e$ extend using $rs$, and those using $e$ extend in
two ways using the four-cycle $urvsu$. Both types occur, proving
matching coverage, and old class separations persist. We can
delete $r,s$ together by avoiding $e$. To delete $r$ and any
old vertex $w$, match $s$ to an end of $e$ in a different class
from $w$ and delete that end and $w$ in the old graph. The same
works for $s$. Thus we have at least six classes, and the outside
matching is unchanged.

\minihead{Restoring the ends}
In either case work in the ambient graph with $e$ replaced by
$K_4-uv$. If the even $a,a'$-path was contracted, split its image
along that path. Assign each edge to its actual terminal.
An end on the even path goes to its even position, and an end
internal to an odd path goes provisionally to its terminal on
the same side. For each such displaced end $x$ on an odd path
from $w$ to $w'$, split $w$ along the even segment from $w$ to $x$.
Move the new edge and the edge towards $w'$ to $x$, leaving all
other incidences at $w$. The rest of the path is odd. The displaced
ends use distinct paths.

Restore all odd paths, including the two ears. By
Lemma~\ref{lem:split} the subgraph lifts with $c$ unchanged and
at least six classes. Each pair graph has a perfect matching on
its unused internal vertices. Thus the lift is conformal in $L^+$
and hence in $G$.
\end{proof}

\begin{proposition}\label{prop:all}
Every matching covered graph $G$ with $q(G)\ge6$ has a conformal
matching covered subgraph with $q(G)$ classes and $c\le2q(G)-7$.
\end{proposition}
\begin{proof}
Start with $q\ge6$ and $c\le5\le2q-7$ by Proposition~\ref{prop:six}.
Apply~\eqref{eq:step} until the class count reaches $q(G)$.
Each step preserves the inequality.
\end{proof}

\section{The cost of the last step}\label{sec:final}

\noindent The bound in~\eqref{eq:step} depends on how many classes
we gain. The last step may take us far past $k$. We control its
cost by finding a second, smaller subgraph.

Let $\sigma(H)=2q(H)-c(H)$. Recall the double step from $K$ to
$H$ in Section~\ref{sec:step}. We insert $r\le2$ ears to get
$K_0$, add $t$ edges in $E$ to obtain a perfect matching after
the four deletions, and finally add the two edges in
$A=\{a_1a_2,b_1b_2\}$. The graph $H$ is an odd subdivision of
$J=K_0+E+A$. By~\eqref{eq:twoears} and Lemma~\ref{lem:forced},
\begin{equation}\label{eq:gain}
 \sigma(H)-\sigma(K)\ge 2(2+2t)-(r+t+2)=2-r+3t .
\end{equation}
We first exploit the $t$ forced edges and then consider the
two insertions that could prevent $\sigma$ from increasing.

\subsection{Returning from the graph on groups}

\noindent In the notation of Section~\ref{sec:step}, let
$R=Q+\widehat A$, where $Q=P+E$ is the bipartite graph on groups
and $\widehat A=\{A_1A_2,B_1B_2\}$. Call the edges of $\widehat A$
\emph{marked}. We will work in $R$ and then return to $H$.

\begin{lemma}\label{lem:lift}
Let $T$ be a conformal matching covered subgraph of $R$ containing
both marked edges. Then $H$ has a proper conformal matching covered
subgraph $U$ with $c(U)=c(T)$ and $q(U)\ge q(T)$. Moreover,
$q(H)\ge q(K)-2+q(T)$.
\end{lemma}
\begin{proof}
We expand $R$ inside $J$. Each group becomes a tree with its
edges replaced by even paths. Each virtual edge becomes an odd path.

\minihead{One tree per group}
Fix a group $D$ and a root $x\in D$. By the proof of
Lemma~\ref{lem:four}, its $|D|-1$ one-sided components can be
paired with adjacent vertices of $D$ so as to leave any one vertex
free. Fix a pairing leaving $x$ free.

Start with $x$. Suppose the vertices reached so far form a
proper subset $L$ of $D$. At least $|L|$ one-sided components
have neighbours in $L$, as we could have chosen a pairing
leaving a vertex outside $L$ free. Only $|L|-1$ components have
been used. Choose an unused one with a neighbour in $L$ and
join this neighbour to the vertex paired with the component.
This vertex is new, since each vertex after $x$ was added
with its own component.

To make this join through a component $C$, let $u,v$ be the
ends in $C$ of the two incidence edges. Compare perfect matchings
of $C-u$ and $C-v$. Their symmetric difference gives an even
$u,v$-path with matchable complement in $C$. Use the trivial
path if $u=v$. With the two incidence edges we obtain the desired
even path. Repetition uses each one-sided component exactly once.

\minihead{Joining the trees}
Use the actual direct and marked edges. For a virtual edge use
its two incidence edges $xa,by$ through $W$ fixed in
Lemma~\ref{lem:four}. Comparing perfect matchings of $W$ and
$W-\{a,b\}$ gives an odd $a,b$-path with matchable complement.
No $W$ is used twice, since it joins just one pair of groups and
$Q$ is simple. Unused two-sided components are matchable.
The expansion of $R$ is therefore conformal in $J$.

Now apply Lemma~\ref{lem:split} to $T$, which has at least four
vertices. The lift is proper in $J$. Indeed, deleting $A$ from
the expansion leaves a bipartite graph, whereas $J-A$ contains
the nonbipartite graph $K_0$. Restoring the odd paths of $H$
preserves properness and gives the required $U$.

Each vertex of $T$ is represented by a retained node of its tree
in $X\cup Y$. Representatives of distinct classes remain separated
in $H$ by conformality. Since $K_0$ is also conformal in $H$,
the other $q(K)-2$ classes of $K_0$ remain distinct from those
representatives and from one another.
\end{proof}

\subsection{When extra edges are needed}

\noindent We want a small subgraph of $R$ in which the $t$ forced
edges still count separately. The order in Lemma~\ref{lem:forced}
allows us to do this by keeping their right ends.

\begin{lemma}\label{lem:saving}
If $t\ge1$, there is a proper conformal matching covered subgraph
$U$ of $H$ with $\sigma(U)\ge 6+2t$. If $t=1$ and $\sigma(U)=8$,
then $q(U)=6$ and $c(U)=4$.
\end{lemma}
\begin{proof}
Recall the perfect matching $N'$ of $Q-D'$ with
$D'=\{A_1,A_2,B_1,B_2\}$. Take the last edge $e=U_eV_e$ of
$E$ in the order on $N'$. Let $Z=S\cup T$ for the sets
in~\eqref{eq:cut} (Figure~\ref{fig:order}).
Then $A_1,A_2\in Z$ and $B_1,B_2\notin Z$. Every perfect matching of $P$ crosses this cut exactly once,
since matching $S$ into $T$ leaves just one vertex of $T$.
In $N'$ only $e$ crosses the cut. Every other edge of $E$ lies
inside $Z$, since it precedes $e$.

In $P$ take a conformal cycle through $U_e,V_e$ by applying
Little's theorem to incident edges. Include the right end of
each other edge of $E$, if absent, by Lemma~\ref{lem:insert}.
This gives a conformal matching covered subgraph $F$ of $P$
with $c(F)\le 1+(t-1)=t$. A perfect matching $M$ of $P-V(F)$
does not cross the cut. Indeed $F$ is connected and meets both
sides, so a perfect matching of $F$ already uses a crossing edge.

\minihead{Where the forced edges occur}
Superpose $M$ and $N'$. The only crossing edge has both ends
in $F$. Thus no path joins two outside members of $D'$, since
such a path would be odd and join an $A_i$ to a $B_j$.
The four ends move to $F$ along disjoint even paths as in
Section~\ref{sec:step}. None uses an edge of $E$. From an $A_i$
we enter each $N'$-edge at a right vertex outside $F$, and
from a $B_j$ we stay outside $Z$.

Thus every edge of $E$ is on an odd path between vertices of
$F$. None can be on an outside cycle, since its right end lies
in $F$. No such path contains two of these edges, since just
one of its ends is on the right and its interior misses $F$.

Shorten the odd paths to edges, keeping their origins distinct.
As in Section~\ref{sec:step}, choose a minimal set of $t'$ extra
edges giving a perfect matching after deletion of the four new
ends. Every path containing an edge of $E$ must be chosen.
Otherwise lift a matching omitting that path. Use $M$ on unused
interiors and on the remaining cycles, and match each even path
after deleting its original end. This gives a perfect matching
of $Q-D'$ avoiding the corresponding edge of $E$, as that edge
belongs to $N'$ and lies in an odd position. Hence $t'\ge t$.

Add the two marked edges extended along the even paths and
restore the chosen odd paths. We obtain a conformal matching
covered subgraph $T_0$ of $R$ containing both marked edges.
Lemma~\ref{lem:forced} applied to the bipartite base $F$ gives
$q(T_0)\ge4+2t'$, while $c(T_0)\le t+t'+2$. By Lemma~\ref{lem:lift},
\[
 \sigma(U)\ge 2(4+2t')-(t+t'+2)=6+3t'-t\ge6+2t.
\]
When $t=1$ equality forces $t'=1$, $q(U)=6$ and $c(U)=4$.
\end{proof}

\subsection{Can one insertion be saved?}

\begin{lemma}\label{lem:exchange}
Whenever Section~\ref{sec:step} gives a double step from $K$, we
can choose the construction so that if $r=2$, then $t=0$,
$q(H)\ge q(K)+4$, and $H$ has a proper conformal matching
covered subgraph $U$ satisfying
\[
 \text{either}\quad c(U)=4,\quad q(U)\ge6,
 \qquad\text{or}\quad c(U)=5,\quad q(U)\ge7.
\]
\end{lemma}
\begin{proof}
Suppose two ears $I_1,I_2$ were inserted. We try two orders,
stopping each time after the first ear. The two choices $P_1,P_2$
for the last ear must have disjoint interiors. Take $P_2=I_2$.
To obtain the other order consider the ends of $I_2$.
\begin{itemize}
\item If both lie in $K$, interchange the ears and let $P_1=I_1$.
\item If both lie inside $I_1$, let $P_1$ be the segment between
them. Replace this segment by $I_2$ to obtain the first ear.
\item If just one end lies inside $I_1$, follow $I_2$ from $K$
to this end and continue along $I_1$ to the old end in the
same class as the point of contact. This last segment is even.
The unused segment of $I_1$ is $P_1$.
\end{itemize}
In each order both ears are odd and join $X$ to $Y$.

\minihead{Trying one insertion}
In either order let $F$ be $K$ with the first ear. Superpose a
perfect matching $N$ of $(K_0+E)-D_0$ and the matching $M$ of
the interior of the second ear. If no path joins two members of
$D_0$ outside $F$, all four ends can be moved to $F$. We can then
finish the double step as in Section~\ref{sec:step}, using $F$
in place of $K_0$. Indeed, $F$ is conformal in $K_0+E$, both
have $q(K)$ classes, and the insertion rule there was needed
only to prevent a path between two outside ends. We choose the
extra edges afresh. Restoring the old paths simply replaces each
new edge by an odd path. This gives a double step with $r=1$.

Suppose both attempts fail. For each order the superposition has a
path joining two outside ends, one in each class. Its vertices
lie inside the second ear, though it may use edges of $E$.
The two interiors are disjoint, so each contains exactly one pair.
Every edge of $E$ must occur on each of these paths. Indeed,
use the $N$-edges on the path, $M$ on the rest of the interior,
and a perfect matching of $F$ after deleting the other pair.
The latter pair is in opposite classes. This matches
$(K_0+E)-D_0$, hence uses all of $E$ by minimality. The paths
are disjoint, so $E=\varnothing$.

\minihead{The two remaining paths}
With $E$ empty, each of these matching paths follows the second
ear itself. It starts and ends in $M$, whose edges run from $Y$
to $X$ when we read the ear from $X$ to $Y$. Thus after relabelling,
$b_i$ precedes $a_i$ inside $P_i$, and the three segments are odd.

Pass to the graph $P$ on groups, with $X$ on the left. It is
obtained from the simple graph $P^0$ on groups of $K$ by adding
$I_1,I_2$, moving old ends to their groups. Indeed the new vertices
are isolated on deleting the opposite class, and old groups and
virtual adjacencies do not change. Thus the four marked ends
give singleton groups. Only the ends of $P_1,P_2$ can meet other edges of $P$,
so their internal vertices have degree two in $P$. The order is
\[
                  P_i:\qquad u_i,\ b_i,\ a_i,\ v_i .
\]

\minihead{Both ends are common}
Suppose $u_1=u_2=u$ and $v_1=v_2=v$. Take a conformal cycle
$C$ in $P$ through an edge of $P_1$ and an edge of $P^0$ by
Little's theorem. It contains all of $P_1$ and no edge of
$P_2$, since a cycle using both paths would consist of them
alone. The interior of $P_2$ is therefore matched internally
outside $C$. The remaining $u,v$-path of $C$ is odd. Adding
$P_2$ and the two marked edges gives a conformal odd subdivision
of the prism in $R$ (Figure~\ref{fig:prism}(a)). It has six
classes and cyclomatic number four.

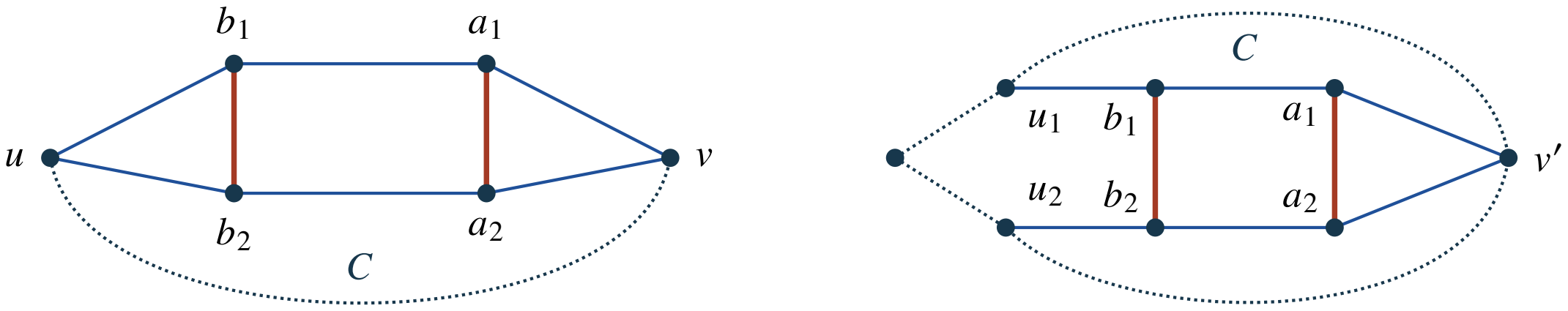
\begin{figure}[ht]
\centering
\begin{tikzpicture}[x=1cm,y=1cm,font=\small]
\begin{scope}
\coordinate (u) at (0,0);
\coordinate (v) at (5.6,0);
\foreach \i/\h in {1/.85,2/-.32}{
 \coordinate (b\i) at (1.66,\h);
 \coordinate (a\i) at (3.94,\h);
 \draw[blue,thick] (u)--(b\i)--(a\i)--(v);
}
\draw[rededge] (b1)--(b2) (a1)--(a2);
\draw[ink,thick,densely dotted] (u) .. controls (.3,-1.75) and (5.3,-1.75) .. (v);
\node[pt,label=left:$u$] at (u){};
\node[pt,label=right:$v$] at (v){};
\node[ink] at (2.8,-.98){$C$};
\foreach \p/\t in {b/b,a/a}{
 \node[pt,label=above:$\t_1$] at (\p1){};
 \node[pt,label=below:$\t_2$] at (\p2){};
}
\node at (2.8,-1.86){(a) Both ends common};
\end{scope}
\begin{scope}[xshift=8.05cm]
\coordinate (y) at (-.42,0);
\coordinate (v) at (5.12,0);
\foreach \i/\h in {1/.63,2/-.63}{
 \coordinate (u\i) at (.58,\h);
 \coordinate (b\i) at (1.93,\h);
 \coordinate (a\i) at (3.55,\h);
 \draw[blue,thick] (u\i)--(b\i)--(a\i)--(v);
 \draw[ink,thick,densely dotted] (y)--(u\i)
    .. controls (1.55,2.57*\h) and (4.9,2.57*\h) .. (v);
}
\draw[rededge] (b1)--(b2) (a1)--(a2);
\node[pt,label=below right:$u_1$] at (u1){};
\node[pt,label=above right:$u_2$] at (u2){};
\foreach \p/\t in {b/b,a/a}{
 \node[pt] at (\p1){};
 \node[pt] at (\p2){};
 \node[below left=0pt] at (\p1){$\t_1$};
 \node[above left=0pt] at (\p2){$\t_2$};
}
\node[pt] at (y){};
\node[pt,label=right:$v'$] at (v){};
\node[ink] at (2.74,1.0){$C$};
\node at (2.6,-1.86){(b) $u_1\ne u_2$ and $v'_1=v'_2=v'$};
\end{scope}
\end{tikzpicture}
\caption{The two vertical edges are marked. In (a) the upper
path and the dotted path form $C$. In (b) the dotted cycle $C$
is chosen before the two paths are added. The two right ends
may be sent to the same vertex of $C$.}
\label{fig:prism}
\end{figure}

\minihead{Two ends on one side are distinct}
By symmetry suppose $u_1\ne u_2$. Both belong to $P^0$, since
an end of $I_2$ inside $I_1$ is common to $P_1,P_2$. Removing
the interiors of $P_1,P_2$ leaves $P^0$, possibly with an even
path from an old right vertex to the common right end. This is
the even segment in the third case above.

Choose a conformal cycle $C$ of $P^0$ through $u_1,u_2$ by
Little's theorem. Fix a perfect matching outside $C$ in $P^0$.
Starting with $C$, attach one matching pair at a time by an
edge from a reached right vertex to an unreached left vertex.
Such an edge exists until all vertices are reached, since the
reached parts are equal in size and the right part satisfies
the strict Hall inequality in $P^0$. Include the extra even
path if present. The attached paths form trees rooted at right
vertices of $C$, with every right vertex at even distance from
its root. Let $v'_i$ be the root for $v_i$ (possibly $v_i$ itself).

On $C$ add the two paths $u_i b_i a_i v'_i$ of length three,
then the two marked edges, as in Figure~\ref{fig:prism}(b).
The paths are odd ears of a bipartite matching covered graph.
The marked edges can be used together with a perfect matching
of $C$, so the resulting graph is matching covered with $c=5$.

There are at least seven classes. Opposite sides were already
separated. The adjacent vertices $a_1,a_2$ are each separated
from every old left vertex $w$. To delete $a_i,w$, use $b_1b_2$,
$a_jv'_j$ for $j\ne i$ and a perfect matching of $C-\{w,v'_j\}$.
This uses only one right end, even when $v'_1=v'_2$.
The same argument works on the right for $b_1,b_2$. Finally, in a perfect
matching of $C$ the two mates of $u_1,u_2$ can be deleted together.
Replace the two incident matching edges by $u_1b_1,u_2b_2,a_1a_2$.
This gives at least three classes on the left and four on the right.

Split the right vertices of $C$ along the trees just constructed,
attaching the paths at $v_1,v_2$, and restore the odd segments
of $P_1,P_2$. The cycle, trees and two paths span $P$.
Any branches trimmed in the lift are matched away from their
roots. Lemma~\ref{lem:split} gives a conformal matching
covered subgraph of $R$ containing both marked edges with $c=5$
and $q\ge7$. In both cases Lemma~\ref{lem:lift} now gives $U$
and $q(H)\ge q(K)-2+6$.
\end{proof}

\subsection{Choosing the starting graph}

\noindent From now on use the choice in Lemma~\ref{lem:exchange}
at every double step. Then \emph{every double step increases
$\sigma$ strictly}. For $r\le1$ this follows from~\eqref{eq:gain}.
For $r=2$ the gain is at least four classes at a cost of four cycles.

Fix $k\ge7$. By transitivity we may take $G$ to be inclusion-minimal
among conformal matching covered subgraphs with at least $k$ classes.
Assume $c(G)\ge2k-6$. Let $s$ be the maximum of $\sigma$ over
the proper conformal matching covered subgraphs of $G$.
By Proposition~\ref{prop:six}, one of these has $q\ge6$ and
$c\le5$, so $s\ge7$.

Choose a graph $G_0$ attaining $s$ with as few classes as possible.
Starting at $G_0$, apply Section~\ref{sec:step} repeatedly.
We can start since $2q(G_0)\ge s$. The class count increases
and every proper stage still has $\sigma=s$. Hence we reach $G$,
and only the last step can be double. Let $K$ be the last proper
stage and let $q=q(K)\le k-1$. A single ear at the last step
would give $c(G)\le2q-s+2\le2k-7$. Thus the last step is double,
and~\eqref{eq:twoears} gives
\begin{equation}\label{eq:charge}
 0\le 2(k-1-q)+\bigl(c(G)-(2k-6)\bigr)=r+t+6-s .
\end{equation}
If $r\le1$ and $t=0$, then $s\ge7\ge r+t+6$.
If $r\le1$ and $t>0$, Lemma~\ref{lem:saving} gives
$s\ge6+2t\ge r+t+6$. For $r=2$, Lemma~\ref{lem:exchange}
gives $t=0$ and $s\ge8$. Thus both terms on the left vanish.
We have $c(G)=2k-6$ and $q(K)=k-1$. In particular $f_*(7)=8$
by the example in the introduction.

Equality leaves just three possibilities. In each row the result
on the right gives a proper conformal matching covered subgraph
$U$ with six classes and $\sigma(U)=s$.
\[
\begin{array}{c@{\quad}c@{\quad}c|c|l}
 r & t & s & (q(U),c(U)) & \text{Source}\\ \hline
 1 & 0 & 7 & (6,5)& \text{Proposition~\ref{prop:six}}\\
 1 & 1 & 8 & (6,4)& \text{Lemma~\ref{lem:saving}, equality}\\
 2 & 0 & 8 & (6,4)& \text{Lemma~\ref{lem:exchange}}
\end{array}
\]
In the first row $q(U)\ge6$ and $c(U)\le5$ must be equalities
since $\sigma(U)\le7$. In the last row $q(U)\ge7$ would give
$\sigma(U)\ge9$. Thus $q(G_0)\le6$ by the choice of $G_0$.
Also $r>0$ in every row.

\section{Saving the last cycle}\label{sec:exact}

\noindent Suppose $k\ge8$ and $c(G)\ge2k-6$. Since $q(G_0)\le6$
and $q(K)=k-1>6$, the last proper stage $K$ has a predecessor
$H$. We will remove an edge added between $H$ and $K$ while
keeping the last two ears and at least $k$ classes.

\subsection{Where the new class lies}

\noindent The step from $H$ to $K$ adds a single ear, possibly
after an insertion, since every double step increases $\sigma$.
Here $\sigma(H)=\sigma(K)$, so the cost is twice the gain in
classes. The gain is therefore one, the cost two and $q(H)=k-2$.

\begin{figure}[ht]
\centering
\begin{tikzpicture}[x=1cm,y=1cm,font=\small]
\draw[ink!50,rounded corners=7pt,fill=ink!3] (-2.8,-1.02) rectangle (2.8,.05);
\node at (0,-.56) {$H$};
\coordinate (w) at (0,.05);
\coordinate (b) at (-2.3,.05);
\coordinate (c) at (2.3,.05);
\coordinate (x) at (0,1.94);
\draw[blueedge] (w)--(x);
\draw[rededge] (b)--(x)--(c);
\foreach \v in {w,b,c,x}\node[pt] at (\v){};
\node[below] at (w){$w$};
\node[below] at (b){$b$};
\node[below] at (c){$c$};
\node[above] at (x){$x$};
\node[right] at (0,.92){$P_w$};
\node[above left] at (-1.26,.91){$P_b$};
\node[above right] at (1.26,.91){$P_c$};
\end{tikzpicture}
\caption{The step from $H$ to $K$. The dashed path is even.
The two solid paths are odd. The new class consists of the odd
positions on the dashed path.}
\label{fig:three}
\end{figure}
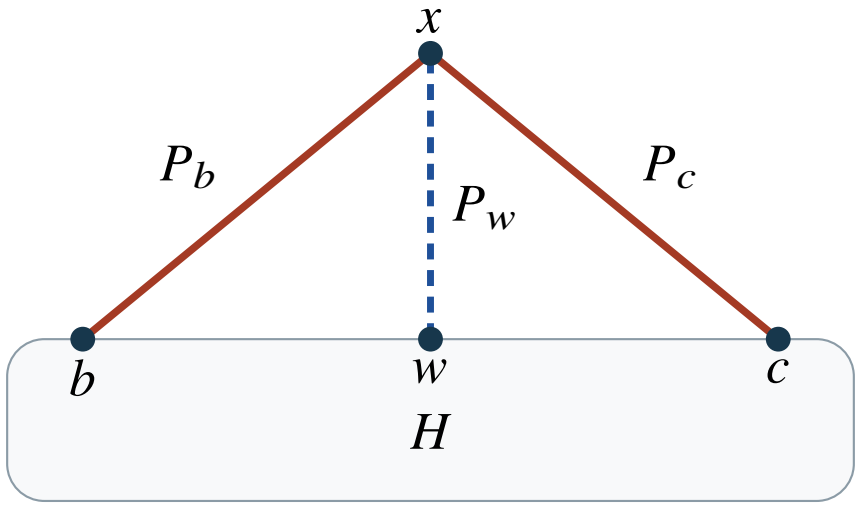

Let $x$ be the end included by the insertion in Section~\ref{sec:step}.
The inserted ear runs from $w$ through $x$ to $b$ in
Figure~\ref{fig:three}. Let $W,B$ be the classes of $w,b$ in $H$.
Label the ends so that the extension of $B$ after the insertion
is the class that splits when the next ear is added. Before that
addition $x$ has all its neighbours in $B$, so $x$ is in $W$. The portions $P_w,P_b$
from $x$ to $w,b$ are even and odd, respectively. The next ear
$P_c$ runs from $x$ to a vertex $c$ in a third class $C$.
Indeed its other end is outside $B$ and in a class different
from $W$. Hence $c$ lies in $H$, as the inserted ear uses only
$W,B$.

For $d=b,c$ let $K_d=H\cup P_w\cup P_d$. Each graph adds one
odd ear between different classes of $H$ and is conformal in $K$,
since the unused odd path has a matchable interior. Therefore
$q(K_d)=q(H)$, as any increase at cost one would give
$\sigma(K_d)>s$.

The odd positions on $P_w$ belong to $B$ in $K_b$ and to $C$
in $K_c$. Since $B\ne C$, every vertex of $H$ is separated from
these positions in at least one of the two graphs, hence in $K$.
As $q(K)=q(H)+1$, the odd positions form a single new class $Z$
and no class of $H$ splits. By the degree-two rule the even
positions on $P_w$ are in $W$, and $P_b,P_c$ alternate between
$W,B$ and $W,C$, respectively.

\subsection{Keeping the matching after four deletions}

\noindent Recall how the last step builds $G$. Starting at $K$, the
inserted ears followed by the edges of $E$ give $F=K_0+E$.
They all join $X$ to $Y$, and $q(F)=q(K)$. The graph $F-D_0$
has a perfect matching. Adding $A$ and restoring the odd paths
gives $G$. We want to remove an edge of $P_b$ or $P_c$ without
losing this matching property.

If one of $X,Y$ is $Z$, the other must be $W$. Indeed, there
is at least one insertion by Section~\ref{sec:final}. Its end
in $Z$ previously had both neighbours in $W$. A new neighbour
outside $W$ would contradict $B(K_0)=B(K)$.

\minihead{Two observations}
First, we may contract an even path in $F$ if all even positions
are in one class and all odd positions have degree two and avoid
$D_0$. The odd positions must match all but one even position.
Thus perfect matchings project, and the contracted graph is
matching covered. At most one vertex of $D_0$ is on the path,
since $F-D_0$ has a perfect matching. That matching projects as
well. Conversely a matching after two deletions lifts, using any
even position to represent a deleted contracted vertex.
In particular vertices of one class outside the path or at even
positions stay together if their images are distinct.
We keep the notation $D_0$ for the four images.

Second, adding an odd ear between two different classes preserves
those two classes on the old vertices. Replace the ear by an edge.
Deleting either class removes that edge, so the class remains
intact by Theorem~\ref{thm:class-components}. Restoring the ear
extends the two classes by alternation. Thus we can put back a
sequence of such ears as soon as their old ends are assigned to
the two corresponding classes.

\minihead{Case 1. Neither $X$ nor $Y$ is $Z$}
Choose the names $b,c$ so that $\{W,C\}\ne\{X,Y\}$. We contract
$P_w$ to $w$ and shorten $P_c$ to one edge $wc$. The direction of the shortening matters.
\begin{itemize}
\item If $W\in\{X,Y\}$, then $C\notin\{X,Y\}$. Contract the
even path from $w$ through $x$ up to the neighbour of $c$ on
$P_c$. Its odd positions lie in $Z$ or $C$.
\item If $W\notin\{X,Y\}$, contract $P_w$ and, separately,
the even segment from $c$ up to the neighbour of $x$ on $P_c$.
Their odd positions lie in $Z$ and $W$, respectively.
\end{itemize}
Ignore segments of length zero. Each odd position avoids $X,Y$,
so it has degree two and is outside $D_0$. The even
positions of each contracted path belong to a single class.

Let $\bar F$ be the result. All of $Z$ has disappeared. Since
two-point deletion matchings lift, different classes of $\bar F$
require different classes of $F$ other than $Z$. Also $H$ is
conformal in $\bar F$, by pairing the remaining path interiors.
Hence
\[
 q(H)\le q(\bar F)\le q(F)-1=q(H).
\]
In particular the images of $X,Y$ belong to the corresponding
classes of $H$ extended to $\bar F$.

Delete the edge $wc$ just obtained. The remaining graph $F'$
can be built from $H$ by adding the odd path from $w$ to $b$
and then the later ears and $E$ in order. The first path joins
$W$ to $B$. At each later stage the graph so far is conformal
in $\bar F$ and has at least $q(H)$ classes. Thus its partition
is the restriction of that of $\bar F$ by Lemma~\ref{lem:equal}.
The next ends are in distinct classes, so the addition preserves
matching coverage. This proves that $F'$ is matching covered with
the same partition as $\bar F$. Since $wc$ is not an $X,Y$-edge,
the observation after Lemma~\ref{lem:four} gives a perfect matching
of $F'-D_0$.

\minihead{Case 2. The two classes are $Z,W$}
Shorten $P_b,P_c$ to $xb,xc$ by contracting their even initial
segments from $x$ together as a single even path. Its even
positions are in $W$ and its odd positions in $B,C$, so the
first observation applies. In the resulting graph take a perfect
matching after deleting $D_0$. Since $xb,xc$ share $x$, one
is unused. Say it is $xc$. Delete it to obtain $F'$.

What remains of $K$ is $H$ with the odd ear from $w$ through
$x$ to $b$. On this ear the former $Z$ positions now belong
to $B$ and the even positions stay in $W$. Every contact moved
to $x$ was in $W$. Thus the later ears and $E$ can be put back
between $W$ and $B$ by the second observation. The graph $F'$
is matching covered and the chosen matching of $F'-D_0$ still
works.

\begin{proof}[Conclusion of the proof of Theorem~\ref{thm:classes}]
In either case $H$ is conformal in $F'$ by pairing the interiors
of the remaining odd ears. The four vertices of $D_0$ still
lie two each in distinct classes, $X,Y$ in Case 1 and $W,B$
in Case 2. The perfect matching
of $F'-D_0$ allows the two edges of $A$ to be used together.
They split both classes, giving
\[
                  q(F'+A)\ge q(H)+2=k .
\]
The contractions were on disjoint even paths, with all external
edges, including those of $A$, at even positions. Undo them by
Lemma~\ref{lem:split} and restore the odd paths in $G$. The
lift is conformal and matching covered, still has at least $k$
classes and omits the deleted edge or its replacement path.
This contradicts minimality.

Thus $c(G)\le2k-7$ for \mbox{$k\ge8$}. Together with the examples
and the first four values in the introduction, Propositions
\ref{prop:six} and~\ref{prop:all}, and the value at seven in
Section~\ref{sec:final}, this completes the proof.
\end{proof}

\Needspace{12\baselineskip}
\par
\begingroup
\small
\setlength{\parindent}{0pt}
\setlength{\parskip}{0pt}
\hyphenpenalty=10000
\interlinepenalty=10000
\newcommand{\declarationheading}[1]{%
  \par\addvspace{.85\baselineskip}%
  {\normalsize\bfseries #1\par}\nobreak
  \vspace{.18\baselineskip}\noindent\ignorespaces}

\declarationheading{Conflict of interest}
The authors declare that they have no conflict of interest.

\declarationheading{Data availability}
No datasets were generated or analysed during the current study.

\declarationheading{Declaration on the use of AI tools}
AI tools were used to explore proof strategies and possible improvements
to the bounds. AI tools assisted with manuscript preparation and review.
The authors take full responsibility for the mathematical content.
\par
\endgroup

\end{document}